\documentclass[10pt,english]{smfart}

\usepackage[T1]{fontenc}
\IfFileExists{french.ldf}{\usepackage[french,english]{babel}}{%
  \usepackage[english]{babel}\babelprovide[import]{french}}
\usepackage{latexsym,amscd,color}
\usepackage{amsmath,amsfonts,amssymb,mathrsfs}
\usepackage{enumerate,euscript}
\usepackage{amssymb,url,xspace,smfthm}
\IfFileExists{smfhyperref.sty}{\usepackage{hyperref}}{}
\input xy
\xyoption{all}

\newcommand{\BibTeX}{{\scshape Bib}\kern-.08em\TeX}
\DeclareMathOperator{\Gr}{Gr}
\newcommand{\T}{\S\kern .15em\relax }
\newcommand{\AMS}{$\mathcal{A}$\kern-.1667em\lower.5ex\hbox
        {$\mathcal{M}$}\kern-.125em$\mathcal{S}$}

\DeclareMathOperator{\spm}{Spm}

\DeclareMathOperator{\spec}{Spec}

\renewcommand{\P}{\mathbb{P}}

\newcommand{\adeg}{\widehat{\deg}}

\newcommand{\p}{\mathfrak{p}}

\renewcommand{\O}{\mathcal{O}}
\renewcommand{\L}{\overline{L}}

\newcommand{\f}{\mathbb{F}}
\newcommand{\ndot}{\raisebox{.4ex}{.}}

\title{Optimal bounds for non-reduced fibers of projective arithmetic varieties}
\alttitle{Majorations optimales pour les fibres non réduites des variétés arithmétiques projectives}

\date{\today} 
\author{Chunhui Liu}
\address{Institute for Advanced Study in Mathematics\\
Harbin Institute of Technology\\150001 Harbin\\P. R. China}
\email{chunhui.liu@hit.edu.cn}

\begin{document}
\def\smfbyname{}
\begin{abstract}
In this article, we consider a reduced projective arithmetic variety whose fibers are of pure dimension and have no embedded points. We give an upper bound for the product of the norms of the maximal ideals over which the fiber is non-reduced. We construct examples showing that the coefficient of the logarithmic height of the variety in this bound is optimal.
\end{abstract}
\begin{altabstract}
Dans cet article, on considère une variété arithmétique projective r\'eduite dont les fibres sont de dimension pure et sans points immergés. On majore le produit des normes des idéaux maximaux en lesquels la fibre est non réduite. On construit des exemples montrant que le coefficient de la hauteur logarithmique de la variété dans cette majoration est optimal.
\end{altabstract}

\maketitle

\tableofcontents

\section{Introduction}\label{sec:introduction}
Let $K$ be a number field and $\O_K$ its ring of integers. Let $X$ be a reduced closed subscheme of $\mathbb P^n_K$ and $\mathscr X$ its Zariski closure in $\mathbb P^n_{\O_K}$. We denote by $\spm\O_K$ the set of maximal ideals of $\O_K$ and by $\mathscr X_\p$ the fiber of $\mathscr X$ at $\p\in\spm\O_K$. Let
\[
 \mathcal Q(\mathscr X)=\{\p\in\spm\O_K\mid\mathscr X_\p\text{ is not reduced}\}.
\]

Since $K$ is of characteristic zero, the generic fiber $X$ is geometrically reduced \cite[Corollaire (4.6.4)]{EGAIV_2}. The morphism $\mathscr X\to\spec\O_K$ is of finite presentation. By \cite[Théorème (9.7.7), (iii)]{EGAIV_3}, the points of $\spec\O_K$ over which the fiber is geometrically reduced form a constructible set. This set contains the generic point and hence a nonempty open subset of $\spec\O_K$. Its complement is finite, so $\mathcal Q(\mathscr X)$ is finite.

It is then natural to ask how large the product of the norms of the maximal ideals in $\mathcal Q(\mathscr X)$ can be. In this article, we give an upper bound for this product in terms of the height of $X$.

\subsection{Earlier estimates}
Suppose that $X$ is of pure dimension $d<n$ and degree $\delta\geqslant2$. In \cite{Liu-reduced}, we first studied the case of hypersurfaces by means of a resultant. We then used the Cayley form of $X$ to treat the case of arbitrary codimension. With the above notation, the main result stated in \cite[Théorème 6.1]{Liu-reduced} is
\[
 \frac{1}{[K:\mathbb Q]}\sum\limits_{\p\in\mathcal Q(\mathscr X)}\log N(\p)
 \leqslant (2\delta-1)h_{\overline{\O(1)}}(X)+O_{n,d}(\delta^2\log\delta),
\]
where $h_{\overline{\O(1)}}(X)$ is the Arakelov height of $X$ with respect to the standard Fubini--Study metrics, and $N(\p)=\#(\O_K/\p)$. The additive term is given explicitly in the theorem. For its order of growth, see \cite[Remarque 6.2]{Liu-reduced}.

\subsubsection{}
Similar questions have been studied for reducible fibers. Using the arithmetic B\'ezout theorem in \cite{BGS94}, Ern\'e \cite{Erne_hypersurface} bounded the product of the norms of the maximal ideals at which the reduction of a geometrically integral hypersurface is reducible. In \cite{Erne_general}, she used Chow forms to study the decomposition of a geometric fiber into two closed subschemes of prescribed degrees in arbitrary codimension.

For a geometrically integral hypersurface over $\mathbb Q$, Ruppert \cite[Korollare 1--2]{Ruppert1986} gave upper bounds for the product of the primes of non-geometrically integral reduction. In \cite[Propositions 4.1, 4.3 and Theorem 4.5]{Liu-non-geometricallyintegral}, we extended these estimates to arbitrary number fields and treated the case of higher codimension.

\subsubsection{}
We return to the coefficient $2\delta-1$ in \cite[Théorème 6.1]{Liu-reduced}. It already occurs in the estimate for hypersurfaces \cite[Théorème 5.5]{Liu-reduced}. After a linear change of coordinates, we write the defining equation as a polynomial of degree $\delta$ in the last variable. The modified resultant in \cite[(17)]{Liu-reduced} is homogeneous of degree $2\delta-2$ in the coefficients of the equation.

When the leading coefficient vanishes after reduction, a repeated factor may involve only the other variables. It then becomes a unit over the field of rational functions in these variables and gives no multiple finite root. In \cite{Liu-reduced}, we estimated the contribution of the maximal ideals dividing the leading coefficient separately. This accounts for the additional copy of the height.

In higher codimension, the passage to the Cayley form in \cite[(25)]{Liu-reduced} involves only the fundamental cycle of the fiber. A component of smaller dimension makes no contribution to the cycle of dimension $d$ or to its height. Even in pure dimension, a fiber may be non-reduced at an embedded point while all its generic multiplicities are equal to one.

\subsection{Bounds for non-reduced fibers}
Let $X\subset\mathbb P^n_K$ be reduced of pure dimension $d<n$ and degree $\delta\geqslant2$. Suppose that the closed fibers of $\mathscr X$ have no embedded associated points. In Theorem \ref{thm:plucker-bound}, we prove that
\[
 \frac{1}{[K:\mathbb Q]}\sum\limits_{\p\in\mathcal Q(\mathscr X)}\log N(\p)
 \leqslant (2\delta-2)h_{\overline{\O(1)}}(X)+O_{n,d}(\delta^2).
\]
The additive term is independent of $K$ and is given explicitly in \eqref{eq:pure-arithmetic-intro}.

For a hypersurface, the hypothesis on the closed fibers is automatic. In this case, Theorem \ref{thm:main} gives the same coefficient $2\delta-2$ for the logarithmic height $h(X)$ of the defining equation, with the explicit constant in \eqref{eq:constant}.

The coefficient $2\delta-2$ is optimal even over $\mathbb Q$. Using the density theorem of Bhargava, Shankar and Wang \cite[Theorem 1]{BSW2025}, we construct integral hypersurfaces of arbitrarily large height defined by binary forms with squarefree discriminant. For these hypersurfaces, the product of the primes of non-reduced reduction is the absolute value of the discriminant. We can choose the forms so that the logarithm of this product exceeds $(2\delta-2)h(X)$ by an arbitrarily small amount (see Theorem \ref{thm:optimal}).

By embedding these hypersurfaces in a coordinate linear subspace, we deduce the optimality of the coefficient for both the height of the Cayley form and the Arakelov height in every dimension $0\leqslant d<n$ (see Corollary \ref{cor:plucker-sharp}).

\subsubsection{}
The modified resultant used in \cite{Liu-reduced} is, up to sign, the discriminant of the binary form obtained by homogenizing to degree $\delta$ in the last variable. A repeated factor involving this variable gives a multiple finite root. If the factor is independent of this variable, the degree in the last variable is at most $\delta-2$, so the homogenization has a multiple root at infinity. The discriminant vanishes in both cases. We may therefore omit the separate estimate for the leading coefficient.

In the proof of Theorem \ref{thm:main}, we keep the coefficients of the change of coordinates indeterminate. This avoids the increase in height due to the choice of integral coefficients in \cite[Lemme 5.4]{Liu-reduced} and gives the estimate $O_n(\delta^2)$ for the additive term.

A closed fiber without embedded associated points is non-reduced if and only if a component occurs with multiplicity greater than one in its fundamental cycle. We restrict the Cayley form of $X$, written in Pl\"ucker coordinates, to a general line on the Grassmannian. Over $K$, the resulting binary form has $\delta$ distinct geometric roots. At a maximal ideal in $\mathcal Q(\mathscr X)$, the reduction of a primitive Cayley form has a repeated factor, so the discriminant of its restriction vanishes modulo this ideal.

Applying the argument for hypersurfaces, we obtain \eqref{eq:plucker-bound} in terms of the height of the Cayley form and then apply Proposition \ref{prop:cayley-height-comparison} to pass to the Arakelov height.

\subsection{Organization of the article}
In Section \ref{sec:arithmetic}, we recall the height of a polynomial, the local equations of a hypersurface and the discriminant of a binary form. Section \ref{sec:hypersurfaces} treats the case of hypersurfaces, and Section \ref{sec:plucker} extends the estimate to varieties of pure dimension by means of Cayley forms. In Section \ref{sec:optimal}, we construct the examples proving optimality.

\section{Heights and discriminants}\label{sec:arithmetic}
In this section, we recall the height of a polynomial over a number field and describe the closed fibers of the Zariski closure of a hypersurface. We then introduce the discriminant of a binary form, which we use to detect repeated factors after reduction.

\subsection{Coefficient heights and norms}
We first recall the normalization of absolute values over a number field. We use this normalization for the coefficient heights of both the equation of a hypersurface and the Cayley form of a projective variety.

\subsubsection{}
Let $K$ be a number field, and let $\O_K$ be its ring of integers. We denote by $M_{K,\infty}$ the set of infinite places of $K$, by $M_{K,f}$ the set of finite places of $K$, and by $M_K=M_{K,f}\sqcup M_{K,\infty}$ the set of places of $K$. For $v\in M_K$, let $K_v$ be the completion of $K$ at $v$. We write $\mathbb Q_v=\mathbb Q_p$ if $v$ lies above the rational prime $p$, and $\mathbb Q_v=\mathbb R$ if $v\in M_{K,\infty}$.

For $v\in M_K$ and $x\in K$, we use the field norm $N_{K_v/\mathbb Q_v}$ to define
\[
 |x|_v=\left|N_{K_v/\mathbb Q_v}(x)\right|_v^{1/[K_v:\mathbb Q_v]},
\]
where on $\mathbb Q_v$ we take the usual real absolute value or the $p$-adic absolute value with $|p|_p=p^{-1}$. In particular, at a complex place $|x|_v$ is the usual complex modulus. With this convention the product formula (cf. \cite[Chap. III, (1.3) Proposition]{Neukirch})
\begin{equation}\label{eq:product-formula}
 \prod_{v\in M_K}|x|_v^{[K_v:\mathbb Q_v]}=1
\end{equation}
holds for every $x\in K^\times$.

We denote by $\spm\O_K$ the set of maximal ideals of $\O_K$. For $\p\in\spm\O_K$, we write $\f_\p=\O_K/\p$, $N(\p)=\#(\O_K/\p)$, and denote by $v_\p(\ndot)$ the valuation with respect to $\p$ with value group $\mathbb Z$, setting $v_\p(0)=+\infty$. At the finite place $v$ corresponding to $\p$, we have
\[
 {}[K_v:\mathbb Q_v]\log|x|_v=-v_\p(x)\log N(\p),\ \forall\;x\in K^\times.
\]
Indeed, multiplication by a uniformizer on the free $\mathbb Z_p$-module $\O_{K_v}$ has cokernel $\f_\p$. Its determinant therefore has $p$-adic absolute value $N(\p)^{-1}$, whereas multiplication by a unit has determinant in $\mathbb Z_p^\times$. Taking logarithms in \eqref{eq:product-formula}, we obtain
\[
 \sum_{v\in M_{K,\infty}}[K_v:\mathbb Q_v]\log|x|_v
 =\sum_{\p\in\spm\O_K}v_\p(x)\log N(\p).
\]

\subsubsection{}
Let $P\in K[Z_0,\ldots,Z_n]$ be a nonzero polynomial. We write
\[
 P(Z_0,\ldots,Z_n)=
 \sum_{i_0,\ldots,i_n\geqslant0}c_{i_0,\ldots,i_n}Z_0^{i_0}\cdots Z_n^{i_n},
\]
where only finitely many coefficients are nonzero. For every $v\in M_K$, set
\[
 \|P\|_{\infty,v}=\max_{i_0,\ldots,i_n\geqslant0}|c_{i_0,\ldots,i_n}|_v.
\]
The \textit{absolute logarithmic height} of its coefficient vector is
\begin{equation}\label{eq:height}
 h(P)=\sum_{v\in M_K}\frac{[K_v:\mathbb Q_v]}{[K:\mathbb Q]}\log\|P\|_{\infty,v}.
\end{equation}
For $a\in K^\times$, the product formula \eqref{eq:product-formula} gives $h(aP)=h(P)$. If $c$ is any nonzero coefficient of $P$, then we have $|c|_v\leqslant\|P\|_{\infty,v}$ at every $v\in M_K$. Applying the product formula to $c$, we obtain $h(P)\geqslant0$.

For $\p\in\spm\O_K$, let
\[
 m_\p(P)=\min_{i_0,\ldots,i_n\geqslant0}v_\p(c_{i_0,\ldots,i_n}).
\]
The maximum absolute value of a coefficient at the corresponding place $v$ is attained precisely at the coefficients of least valuation. Thus
$[K_v:\mathbb Q_v]\log\|P\|_{\infty,v}=-m_\p(P)\log N(\p)$, and \eqref{eq:height} reads
\[
 h(P)=\frac{1}{[K:\mathbb Q]}\left(
 \sum_{v\in M_{K,\infty}}[K_v:\mathbb Q_v]\log\|P\|_{\infty,v}
 -\sum_{\p\in\spm\O_K}m_\p(P)\log N(\p)\right).
\]

Let $X=V_+(f)$ be the hypersurface in $\mathbb P^n_K$ defined by the homogeneous polynomial
\[
 f(T_0,\ldots,T_n)=
 \sum_{i_0+\cdots+i_n=\delta}
 c_{i_0,\ldots,i_n}T_0^{i_0}\cdots T_n^{i_n}
\]
of degree $\delta\geqslant1$. We define the \textit{naive height} of $X$ by $h(X)=h(f)$. Two equations defining the same hypersurface as a closed subscheme differ by a nonzero scalar, so this definition is independent of the equation.

\subsubsection{}
For $v\in M_{K,\infty}$, we also use the sum of the absolute values of the coefficients of $P$, denoted by
\[
 \|P\|_{1,v}=\sum_{i_0,\ldots,i_n\geqslant0}|c_{i_0,\ldots,i_n}|_v .
\]
For a polynomial with integer coefficients, this norm is the same at every infinite place, and we write it as $\|P\|_1$. 

Let $Q\in K[Z_0,\ldots,Z_n]$. In forming $PQ$, each pair consisting of a term of $P$ and a term of $Q$ contributes to just one coefficient of $PQ$. Applying the triangle inequality to each coefficient of $PQ$ and of $P+Q$, we obtain
\begin{equation}\label{eq:norm-product}
 \|PQ\|_{1,v}\leqslant\|P\|_{1,v}\|Q\|_{1,v}\text{, and }
 \|P+Q\|_{1,v}\leqslant\|P\|_{1,v}+\|Q\|_{1,v}.
\end{equation}

Let $\Phi\in\mathbb Z[A_0,\ldots,A_s]$ be homogeneous of degree $r\geqslant1$, and let $P_0,\ldots,P_s$ be polynomials over $K$ in the same variables. Write each term of $\Phi$ as $b_{j_0,\ldots,j_s} A_0^{j_0}\cdots A_s^{j_s}$, with $j_0+\cdots+j_s=r$. By \eqref{eq:norm-product}, its contribution after substitution has norm at most
\[
 |b_{j_0,\ldots,j_s}|\prod_{i=0}^s\|P_i\|_{1,v}^{j_i}
 \leqslant |b_{j_0,\ldots,j_s}|\left(\max_{0\leqslant i\leqslant s}\|P_i\|_{1,v}\right)^r .
\]
Summing over the terms gives
\begin{equation}\label{eq:norm-substitution}
 \|\Phi(P_0,\ldots,P_s)\|_{1,v}
 \leqslant\|\Phi\|_1\left(\max_{0\leqslant i\leqslant s}\|P_i\|_{1,v}\right)^r.
\end{equation}

\subsection{Local equations of a hypersurface}
Let $X\subset\mathbb P^n_K$ be a nonempty reduced closed subscheme of pure dimension $d$ and degree $\delta$, so that every irreducible component has dimension $d$. We denote by $\mathscr X$ its Zariski closure in $\mathbb P^n_{\O_K}$ and by $\mathscr X_\p=\mathscr X\times_{\spec\O_K}\spec\f_\p$ its fiber at $\p$. We consider the set
\begin{equation}\label{eq:bad-set}
 \mathcal Q(\mathscr X)=\{\p\in\spm\O_K\mid \mathscr X_\p\text{ is not reduced}\}.
\end{equation}
Our aim is to give an upper bound for
\[
 \frac{1}{[K:\mathbb Q]}\sum_{\p\in\mathcal Q(\mathscr X)}\log N(\p)
\]
in terms of the height of $X$, with an additive constant depending only on $n$, $d$ and $\delta$.

\subsubsection{}
Suppose that $X$ is a hypersurface in $\mathbb P^n_K$, and let $\mathscr X$ be its Zariski closure in $\mathbb P^n_{\O_K}$. The coefficients of a defining equation may generate a nonprincipal fractional ideal of $\O_K$. To describe $\mathscr X_\p$, we choose a defining equation over the discrete valuation ring $\O_{K,\p}$.

Let $R$ be a discrete valuation ring with fraction field $K(R)$, uniformizer $\pi$, residue field $k$, and valuation $v$ normalized by $v(\pi)=1$. For a nonzero polynomial $P$ over $K(R)$, write $m(P)$ for the least valuation of its coefficients. A polynomial over $R$ is \textit{primitive} if $m(P)=0$. For nonzero polynomials $P,Q$ over $K(R)$,
\begin{equation}\label{eq:content-product}
 m(PQ)=m(P)+m(Q).
\end{equation}
Indeed, $\pi^{-m(P)}P$ and $\pi^{-m(Q)}Q$ have nonzero reductions, whose product is nonzero since the polynomial ring over $k$ is a domain.

\begin{lemm}[{\cite[Corollary 6.3]{GTM150}}]\label{lem:DVR-flat}
Every torsion-free module over a discrete valuation ring is flat.
\end{lemm}

\begin{lemm}\label{lem:closure}
Let $f\in K(R)[T_0,\ldots,T_n]$ be nonzero and homogeneous of positive degree, and put $f_R=\pi^{-m(f)}f$. The schematic closure of $V_+(f)$ in $\mathbb P^n_R$ is $V_+(f_R)$. It is flat over $R$ and its special fiber has equation $\bar f_R\ne0$ over $k$.
\end{lemm}
\begin{proof}
For simplicity, put $S=R[T_0,\ldots,T_n]$. If $f_Rq\in S$ for a nonzero $q\in K(R)[T_0,\ldots,T_n]$, then \eqref{eq:content-product} gives $m(q)=m(f_Rq)\geqslant0$. Thus $(f)S[1/\pi]\cap S=(f_R)S$. 

The quotient $S/(f_R)$ injects into its generic fiber. Localizing at each $T_j$ and taking degree zero gives the same injection on every standard affine chart. This identifies $V_+(f_R)$ with the schematic closure and gives flatness by Lemma \ref{lem:DVR-flat}. Reduction of the primitive equation gives the assertion about the special fiber.
\end{proof}

Since localization on the base preserves kernels, this description applies to the schematic closure $\mathscr X$ over every $\O_{K,\p}$.

\subsubsection{}
We recall the following criterion for a projective hypersurface. For its affine analogue, see \cite[Exercise 2.4.1]{LiuQing} and \cite[Proposition A.1]{Liu-non-geometricallyintegral}. 
\begin{lemm}[{\cite[Remarque 5.2]{Liu-reduced}}]\label{lem:reduced}
Let $k$ be a field, let $n\geqslant1$, and let $F\in k[T_0,\ldots,T_n]$ be a nonzero homogeneous polynomial of positive degree. Then $V_+(F)$ is reduced if and only if $F$ is squarefree over $k$.
\end{lemm}

If $\deg F=\delta$, multiplication by $F$ gives the exact sequence of graded $k$-modules
\[
 0\longrightarrow k[T_0,\ldots,T_n](-\delta)\xrightarrow{\ \cdot F\ }
 k[T_0,\ldots,T_n]\longrightarrow k[T_0,\ldots,T_n]/(F)\longrightarrow0.
\]

In degree $m\geqslant\delta$, the dimensions of the first two nonzero terms are $\binom{m-\delta+n}{n}$ and $\binom{m+n}{n}$. The Hilbert polynomial of $V_+(F)$ is therefore $\binom{m+n}{n}-\binom{m-\delta+n}{n}$. Its leading coefficient is $\delta/(n-1)!$, so $V_+(F)$ has degree $\delta$.

\subsection{The fixed-degree discriminant}\label{sec:discriminant}

The degree of a polynomial in the elimination variable can drop after reduction. To keep track of roots at infinity, we use the discriminant of its homogenization to the original degree.

\subsubsection{}
Fix $\delta\geqslant2$ and let $P(T)=\sum\limits_{i=0}^{\delta}a_iT^i$, where $a_0,\ldots,a_\delta$ are independent indeterminates over $\mathbb Z$. For $Q(T)=\sum\limits_{j=0}^e b_jT^j$ with $e\geqslant1$, we use the \textit{Sylvester determinant} $\operatorname{Res}_{\delta,e}(P,Q)$ with the following order of the rows. In the first $e$ rows we take the coefficients of $T^{e-1}P,\ldots,P$, and in the last $\delta$ rows those of $T^{\delta-1}Q,\ldots,Q$. The columns correspond to $T^{\delta+e-1},\ldots,1$ in this order. The matrix thus has $\delta+e$ rows and columns. We keep all these rows and columns even when a leading coefficient becomes zero under specialization.

\begin{lemm}\label{lem:universal-discriminant}
We keep the above notation. There is a homogeneous polynomial $\Delta_\delta\in\mathbb Z[a_0,\ldots,a_\delta]$ of degree $2\delta-2$ such that
\begin{equation}\label{eq:res-disc}
 \operatorname{Res}_{\delta,\delta-1}(P,P')=(-1)^{\delta(\delta-1)/2}a_\delta\Delta_\delta(a_0,\ldots,a_\delta).
\end{equation}
Its coefficients satisfy
\begin{equation}\label{eq:disc-norm}
 \|\Delta_\delta\|_1\leqslant(2\delta-1)!\,\delta^\delta.
\end{equation}
For a binary form over a field with factorization
\[\sum_{i=0}^\delta a_iT^iS^{\delta-i}=\prod_{j=1}^\delta(u_jT+v_jS)\]
over one of its algebraic closures, we have
\begin{equation}\label{eq:binary-product}
 \Delta_\delta(a_0,\ldots,a_\delta)
   =\prod\limits_{1\leqslant i<j\leqslant \delta}(u_iv_j-u_jv_i)^2.
\end{equation}
In particular, the discriminant of a nonzero binary form vanishes precisely when two of its geometric roots coincide.
\end{lemm}
\begin{proof}
Take $e=\delta-1$ and $Q=P'$ in the definition of the Sylvester determinant above. Only the rows for $T^{\delta-2}P$ and $T^{\delta-1}P'$ have a nonzero entry in the first column. Those entries are $a_\delta$ and $\delta a_\delta$, respectively. Expansion in that column shows that $a_\delta$ divides the determinant in $\mathbb Z[a_0,\ldots,a_\delta]$. Define $\Delta_\delta$ to be the quotient multiplied by $(-1)^{\delta(\delta-1)/2}$. Every nonzero term of the determinant is a product of $2\delta-1$ entries linear in the $a_i$, so the quotient is homogeneous of degree $2\delta-2$.

Consider one of the $(2\delta-1)!$ terms in the permutation expansion. Each nonzero entry from a row of $P$ is an $a_i$, and each nonzero entry from a row of $P'$ is $i a_i$ for some $1\leqslant i\leqslant\delta$. There are $\delta$ rows of the second kind. Hence the absolute value of the integer multiplying the coefficient monomial is at most $\delta^\delta$. Dividing the term by the factor $a_\delta$ coming from the first column leaves this integer unchanged. The triangle inequality, after collecting equal monomials, gives \eqref{eq:disc-norm}.

We denote by $\alpha_1,\ldots,\alpha_\delta$ the roots of $P$ when $a_\delta\ne0$. For a generic $Q$ of degree $e$, by the root formula for the resultant \cite[Chap. 12, \S 1A, (1.3)]{Gelfandal94}, we obtain
\begin{equation}\label{eq:resultant-roots}
 \operatorname{Res}_{\delta,e}(P,Q)=a_\delta^e\prod\limits_{i=1}^\delta Q(\alpha_i).
\end{equation}
For a fixed $P$, both sides are polynomial in the $b_j$, so the identity still holds when $\deg Q<e$. In particular, if $Q=1$, the last $\delta$ rows have an identity matrix in the last $\delta$ columns and zeros in the first $e$ columns. The first $e$ columns in the top block are upper triangular with diagonal $a_\delta$. Thus the determinant is $a_\delta^e$, as required by our sign convention.

For $Q=P'$, use $P' (\alpha_i)=a_\delta\prod\limits_{j\ne i}(\alpha_i-\alpha_j)$. Pairing the factors for $(i,j)$ and $(j,i)$ gives
\[
 \operatorname{Res}_{\delta,\delta-1}(P,P')
 =(-1)^{\delta(\delta-1)/2}a_\delta^{2\delta-1}
       \prod_{1\leqslant i<j\leqslant\delta}(\alpha_i-\alpha_j)^2 .
\]
After division as in \eqref{eq:res-disc}, the remaining power of $a_\delta$ is $2\delta-2$. The discriminant of \cite[Chap. 12, \S 1B, (1.23)]{Gelfandal94} differs by $(-1)^{\delta(\delta-1)/2}$.

Over the fraction field of $\mathbb Z[u_1,v_1,\ldots,u_\delta,v_\delta]$, substitute $a_\delta=\prod\limits_{i=1}^{\delta}u_i$ and $\alpha_i=-v_i/u_i$. In the product of squared differences, each $u_i$ occurs in the denominator to the power $2(\delta-1)$, which cancels its power in $a_\delta^{2\delta-2}$. This proves \eqref{eq:binary-product} in the fraction field. Both sides are polynomials with integer coefficients in the $u_i,v_i$, so the identity holds in every characteristic, including when some $u_i=0$. Two nonzero linear forms have the same zero in $\mathbb P^1$ precisely when they are proportional. This proves the last assertion.
\end{proof}

\subsubsection{}
For a commutative ring $R$ and $P=\sum\limits_{i=0}^{\delta}a_iT^i\in R[T]$, let
\begin{equation}\label{eq:fixed-degree-definition}
 \operatorname{Disc}_\delta(P)=\Delta_\delta(a_0,\ldots,a_\delta).
\end{equation}
When several variables occur, we write $\operatorname{Disc}_{\delta,T}$ to indicate the variable in which we take the discriminant. This construction commutes with every homomorphism of coefficient rings, and homogeneity gives
\begin{equation}\label{eq:disc-scaling}
 \operatorname{Disc}_\delta(cP)=c^{2\delta-2}\operatorname{Disc}_\delta(P)\qquad (c\in R).
\end{equation}

\begin{coro}\label{cor:degree-drop}
Let $k$ be a field and let $0\ne P\in k[T]$ have degree at most $\delta$. If $\deg P\leqslant \delta-2$ or if $P$ has a repeated nonconstant factor in $k[T]$, then $\operatorname{Disc}_\delta(P)=0$.
\end{coro}
\begin{proof}
In the first case, $S^{\delta}P(T/S)$ is divisible by $S^2$. In the second, it is divisible by the square of the homogenization of a nonconstant factor. In both cases the assertion follows from \eqref{eq:binary-product}.
\end{proof}

\begin{rema}\label{rem:not-actual-degree}
When $\deg P=\delta-1$, the root at infinity is simple and the discriminant can be nonzero. The identity \eqref{eq:res-disc} defines $\Delta_\delta$ before specialization, so evaluation involves no division by a specialized leading coefficient.
\end{rema}

For a homogeneous polynomial in several variables, the following observation allows us to use a single discriminant, including at the primes where the leading coefficient vanishes.
\begin{lemm}\label{lem:homogeneous-detection}
Let $k$ be a field, and let $F\in k[Z_1,\ldots,Z_s,T]$ be a nonzero homogeneous form of degree $\delta\geqslant2$ with a repeated nonconstant factor. Then its fixed-degree discriminant $\operatorname{Disc}_{\delta,T}(F)$ in the variable $T$ vanishes identically.
\end{lemm}
\begin{proof}
Write $F=g^2h$ with $g$ homogeneous of degree $e\geqslant1$. If $\deg_T g>0$, it remains a nonconstant factor over $k(Z_1,\ldots,Z_s)$. Otherwise $\deg_T F=\deg_T h\leqslant \delta-2e\leqslant\delta-2$. In both cases the assertion follows from Corollary \ref{cor:degree-drop} over the fraction field.
\end{proof}

\section{Non-reduced fibers of a hypersurface}\label{sec:hypersurfaces}
Let $X$ be a reduced hypersurface of degree $\delta$ in $\mathbb P^n_K$, defined by $f\in K[T_0,\ldots,T_n]$. For $\delta\geqslant2$, the argument of \cite[Théorème 5.5]{Liu-reduced} estimates the primes dividing the leading coefficient separately, at the cost of a further copy of $h(X)$.

Here we use the discriminant of the homogenization to degree $\delta$. If a repeated factor of the equation modulo $\p$ involves the elimination variable, the homogenization has a multiple finite root over an algebraic closure of the field of rational functions in the other variables. Otherwise the degree of the equation in the elimination variable is at most $\delta-2$, so the homogenization has a multiple root at infinity.

We first make a change of coordinates with indeterminate coefficients. The discriminant then has a nonzero coefficient over $K$, and the corresponding coefficient for a primitive local equation at $\p$ vanishes modulo $\p$ for every $\p\in\mathcal Q(\mathscr X)$. The degree of the discriminant in the coefficients of $f$ will give the coefficient of $h(X)$ in Theorem \ref{thm:main}.

\subsection{A change of coordinates}\label{sec:shear}
We first describe the change of coordinates over an arbitrary field, so that we may also apply it to the equations of the closed fibers.
\subsubsection{}
Let $K$ be a field. We use two tuples of independent indeterminates, $U=(U_0,\ldots,U_{n-1})$ and $Y=(Y_0,\ldots,Y_{n-1})$. For a nonzero homogeneous form $f\in K[T_0,\ldots,T_n]$ of degree $\delta\geqslant2$, put
\begin{equation}\label{eq:symbolic-shear}
 F_f(U,Y,T)=f(Y_0+U_0T,\ldots,Y_{n-1}+U_{n-1}T,T)
           =\sum\limits_{i=0}^\delta A_i(U,Y)T^i
\end{equation}
with $A_i(U,Y)\in K[U_0,\ldots,U_{n-1},Y_0,\ldots,Y_{n-1}]$, and
\begin{equation}\label{eq:universal-D}
 \mathcal D_f=\mathcal D_f(U,Y)=\operatorname{Disc}_{\delta,T}(F_f(U,Y,T)).
\end{equation}
The change $Y_i\mapsto Y_i+U_iT$ defines a $K[U,T]$-algebra automorphism of $K[U,Y,T]$ with inverse $Y_i\mapsto Y_i-U_iT$. To obtain the coefficient of $T^\delta$ in a term of \eqref{eq:symbolic-shear}, we must choose $U_iT$ from every factor $Y_i+U_iT$. Thus
\begin{equation}\label{eq:leading-coefficient}
 A_\delta(U,Y)=f(U_0,\ldots,U_{n-1},1)\ne0.
\end{equation}
Indeed, the exponent of the last variable in any monomial of $f$ is $i_n=\delta-i_0-\cdots-i_{n-1}$. Distinct monomials of $f$ therefore give distinct monomials of $f(U_0,\ldots,U_{n-1},1)$.
\begin{prop}\label{prop:detection}
We keep all the notation above. Over a field of characteristic zero, a squarefree homogeneous form $f$ of degree $\delta\geqslant2$ satisfies $\mathcal D_f\ne0$. Over any field, $\mathcal D_f=0$ for every nonzero homogeneous form of degree $\delta$ with a repeated nonconstant factor.
\end{prop}
\begin{proof}
Suppose first that $f$ is squarefree over a field $K$ of characteristic zero. Rename the variables $T_0,\ldots,T_n$ as $Y_0,\ldots,Y_{n-1},T$. If $g$ is an irreducible factor of $f$, then $K[Y,T]/(g)$ is a domain, and it remains a domain after adjoining the independent indeterminates $U$. The ideal $(g)$ in $K[U,Y,T]$ is disjoint from $K[U]\setminus\{0\}$. Localization therefore preserves this prime ideal and distinguishes the prime ideals of the different factors. Applying the automorphism in \eqref{eq:symbolic-shear} over $K(U)$ gives a squarefree polynomial $F_f$ in $K(U)[Y,T]$.

By \eqref{eq:leading-coefficient}, the leading coefficient of $F_f$ in $T$ is a unit of $K(U)[Y]$. A factor of $T$-degree zero would divide that unit, so every irreducible factor has positive $T$-degree and is primitive over $K(U)[Y]$. By Gauss's lemma these factors stay irreducible and pairwise nonassociate over $K(U,Y)$. In characteristic zero each is separable. It follows that $F_f$ has $\delta$ distinct roots over an algebraic closure of $K(U,Y)$, and Lemma \ref{lem:universal-discriminant} gives $\mathcal D_f\ne0$.

Let $k$ be a field of any characteristic. If $f=g^2h$ over $k$, the change of coordinates over $k(U)$ preserves homogeneity in $(Y,T)$ and the degree of the nonconstant factor $g$. Lemma \ref{lem:homogeneous-detection} applied to $F_f$ gives $\mathcal D_f=0$ in $k(U)[Y]$, hence in $k[U,Y]$.
\end{proof}

\begin{rema}\label{rem:fixed-shear}
Lemma \ref{lem:homogeneous-detection} also applies after a fixed integral change $Y_i\mapsto Y_i+u_iT$. It detects a repeated factor even at a prime dividing the leading coefficient, the case treated separately in \cite[Démonstration du Théorème 5.5]{Liu-reduced}. When $f$ is squarefree in characteristic zero, keeping $U$ indeterminate ensures that $\mathcal D_f\ne0$ without having to choose the $u_i$.
\end{rema}

\subsubsection{}
Let $K$ be a number field, and let $X=V_+(f)\subset\mathbb P^n_K$ be a hypersurface defined by a homogeneous polynomial $f$ of degree $\delta\geqslant2$. We estimate the coefficients of $\mathcal D_f$ defined in \eqref{eq:universal-D} at the finite and infinite places.

\begin{prop}\label{prop:coefficient-bound}
With the above notation, each coefficient of $\mathcal D_f$ is given by a homogeneous polynomial over $\mathbb Z$ of degree $2\delta-2$ in the coefficients of $f$. For every $v\in M_{K,\infty}$, we have 
\begin{equation}\label{eq:D-bound}
 \|\mathcal D_f\|_{1,v}
 \leqslant (2\delta-1)!\,\delta^\delta\left(2^\delta\binom{n+\delta}{n}\|f\|_{\infty,v}\right)^{2\delta-2}.
\end{equation}
For $\p\in\spm\O_K$ and a nonzero coefficient $b$ of $\mathcal D_f$, we have
\begin{equation}\label{eq:finite-b}
 v_\p(b)-(2\delta-2)m_\p(f)\geqslant0.
\end{equation}
The left-hand side is at least one if the reduction of a primitive local equation for $X$ has a repeated factor.
\end{prop}
\begin{proof}
Under the transformation \eqref{eq:symbolic-shear}, a monomial $T_0^{i_0}\cdots T_n^{i_n}$ of degree $\delta$ becomes
\[
 T^{i_n}\prod_{s=0}^{n-1}(Y_s+U_sT)^{i_s}
 =\sum_{j_0=0}^{i_0}\cdots\sum_{j_{n-1}=0}^{i_{n-1}}
 T^{i_n+j_0+\cdots+j_{n-1}}
 \prod_{s=0}^{n-1}\binom{i_s}{j_s}Y_s^{i_s-j_s}U_s^{j_s}.
\]
In the coefficient $A_\ell(U,Y)$, only the terms with $i_n+j_0+\cdots+j_{n-1}=\ell$ occur. Thus each coefficient of $A_\ell$ is an integral linear form in the $c_{i_0,\ldots,i_n}$. Substituting these into the homogeneous polynomial $\Delta_\delta$ proves the integrality and degree assertion.

For a fixed monomial the binomial coefficients in this expansion are nonnegative, and their sum is
\[
 \prod_{s=0}^{n-1}\sum_{j=0}^{i_s}\binom{i_s}{j}
 =2^{i_0+\cdots+i_{n-1}}\leqslant2^\delta .
\]
Its contribution to $\|F_f\|_{1,v}$ is therefore at most $2^\delta |c_{i_0,\ldots,i_n}|_v$. Moreover, $\|F_f\|_{1,v}=\sum\limits_{\ell=0}^\delta\|A_\ell\|_{1,v}$, since terms with different powers of $T$ are distinct. Summing over the $\binom{n+\delta}{n}$ monomials of degree $\delta$, we obtain
\begin{equation}\label{eq:shear-norm}
 \max_i\|A_i\|_{1,v}\leqslant\|F_f\|_{1,v}
 \leqslant2^\delta\|f\|_{1,v}
 \leqslant2^\delta\binom{n+\delta}{n}\|f\|_{\infty,v}.
\end{equation}
By \eqref{eq:norm-substitution} applied to $\Phi=\Delta_\delta$ and $P_i=A_i$ for $i=0,\ldots,\delta$, we have
\[
 \|\mathcal D_f\|_{1,v}\leqslant\|\Delta_\delta\|_1
      \left(\max_{0\leqslant i\leqslant\delta}\|A_i\|_{1,v}\right)^{2\delta-2}.
\]
Combining \eqref{eq:disc-norm} with \eqref{eq:shear-norm}, we obtain \eqref{eq:D-bound}.

For $\p\in\spm\O_K$, we choose a uniformizer $\pi$ of $\O_{K,\p}$ and write $f_\p=\pi^{-m_\p(f)}f$. Then we have
\begin{equation}\label{eq:D-normalization}
 \mathcal D_{f_\p}=\pi^{-(2\delta-2)m_\p(f)}\mathcal D_f\in \O_{K,\p}[U,Y].
\end{equation}
The coefficient on the left corresponding to $b$ is $\pi^{-(2\delta-2)m_\p(f)}b$. It belongs to $\O_{K,\p}$, which gives \eqref{eq:finite-b}. If $\bar f_\p$ has a repeated factor, the reduction of $\mathcal D_{f_\p}$ equals $\mathcal D_{\bar f_\p}$ since its coefficients are integral polynomials in those of $f_\p$. Proposition \ref{prop:detection} gives $\mathcal D_{\bar f_\p}=0$. In particular the indicated coefficient lies in $\p \O_{K,\p}$, so its valuation is at least one.
\end{proof}

\subsection{The arithmetic estimate}\label{sec:proof}

We apply the product formula to one coefficient of $\mathcal D_f$. We state the argument for a general polynomial, since the same estimate will apply to the Cayley form.

\subsubsection{}
We first give a consequence of the product formula. 
\begin{lemm}\label{lem:arithmetic}
Let $f$ be a nonzero polynomial over a number field $K$, and let $r\geqslant1$ be an integer. Let $b\in K^\times$ and $A>0$. Suppose that
\[
 v_\p(b)-r m_\p(f)\geqslant0, \ \forall\;\p\in\spm\O_K\text{, and }
 |b|_v\leqslant A\|f\|_{\infty,v}^{r},\ \forall \;v\in M_{K,\infty}.
\]
Let $S\subseteq\{\p\in\spm\O_K\mid v_\p(b)>r m_\p(f)\}$. Then $S$ is finite and
\begin{equation}\label{eq:arithmetic}
 \frac{1}{[K:\mathbb Q]}\sum\limits_{\p\in S}\log N(\p)\leqslant r h(f)+\log A.
\end{equation}
\end{lemm}
\begin{proof}
At all but finitely many maximal ideals $\p$, the element $b$ and all the nonzero coefficients of $f$ are units in $\O_{K,\p}$. Thus $v_\p(b)=m_\p(f)=0$ outside a finite set, and $S$ is finite. At each maximal ideal in $S$, the integer $v_\p(b)-r m_\p(f)$ is at least one, and it is nonnegative at every other maximal ideal. Applying the logarithmic form of \eqref{eq:product-formula} to $b$, we have 
\begin{align*}
 \sum\limits_{\p\in S}\log N(\p)
 &\leqslant \sum_{\p\in\spm\O_K}\bigl(v_\p(b)-r m_\p(f)\bigr)\log N(\p)\\
 &=\sum\limits_{v\in M_{K,\infty}}[K_v:\mathbb Q_v]\log|b|_v
    -r\sum_{\p\in\spm\O_K}m_\p(f)\log N(\p).
\end{align*}
For every $v\in M_{K,\infty}$, the hypothesis in the statement gives $\log|b|_v\leqslant\log A+r\log\|f\|_{\infty,v}$. The sum of the local degrees at the infinite places is $[K:\mathbb Q]$, since each real embedding contributes one and each pair of conjugate complex embeddings contributes two. Hence the last expression is at most
\[
 \begin{aligned}
 {}[K:\mathbb Q]\log A
 &+r\left(\sum_{v\in M_{K,\infty}}[K_v:\mathbb Q_v]\log\|f\|_{\infty,v}
          -\sum_{\p\in\spm\O_K}m_\p(f)\log N(\p)\right)\\
 &=[K:\mathbb Q]\bigl(\log A+r h(f)\bigr)
 \end{aligned}
\]
by \eqref{eq:height}. Dividing by $[K:\mathbb Q]$ proves the assertion.
\end{proof}

\subsubsection{}
We now apply Lemma \ref{lem:arithmetic} to the case of reduced hypersurfaces in $\mathbb P^n_K$.
\begin{theo}\label{thm:main}
Let $X$ be a reduced hypersurface in $\mathbb P^n_K$ of degree $\delta$, and let $\mathscr X$ be its Zariski closure in $\mathbb P^n_{\O_K}$. If $\delta\geqslant2$, then the set $\mathcal Q(\mathscr X)$ defined in \eqref{eq:bad-set} is finite and
\begin{equation}\label{eq:main}
 \frac{1}{[K:\mathbb Q]}\sum\limits_{\p\in\mathcal Q(\mathscr X)}\log N(\p)
 \leqslant(2\delta-2)h(X)+C(n,\delta),
\end{equation}
where
\begin{equation}\label{eq:constant}
 C(n,\delta)=(2\delta-2)
       \left(\delta\log2+\log\binom{n+\delta}{n}\right)
       +\log\bigl((2\delta-1)!\,\delta^\delta\bigr).
\end{equation}
If $\delta=1$, we have $\mathcal Q(\mathscr X)=\emptyset$. 
\end{theo}

\begin{proof}
If $\delta=1$, the primitive local equation reduces to a nonzero linear form at every prime, so every closed fiber is reduced. 

Suppose that $\delta\geqslant2$, and choose a homogeneous equation $f$ defining $X$. By Lemma \ref{lem:reduced}, $f$ is squarefree, and Proposition \ref{prop:detection} gives a nonzero coefficient $b$ of $\mathcal D_f$.

By Lemmas \ref{lem:closure} and \ref{lem:reduced}, the maximal ideals in $\mathcal Q(\mathscr X)$ are precisely those at which the primitive local equation of $X$ reduces to a polynomial with a repeated factor. Proposition \ref{prop:coefficient-bound} therefore gives the finite-place inequalities of Lemma \ref{lem:arithmetic}. At each infinite place we have $|b|_v\leqslant\|\mathcal D_f\|_{1,v}$. We may consequently apply the lemma with $r=2\delta-2$, $S=\mathcal Q(\mathscr X)$ and
\[
 A=(2\delta-1)!\,\delta^\delta
       \left(2^\delta\binom{n+\delta}{n}\right)^{2\delta-2}.
\]
Since $\log A=C(n,\delta)$, this proves \eqref{eq:main}.
\end{proof}
By \eqref{eq:constant}, the constant in Theorem \ref{thm:main} satisfies
\[
 C(n,\delta)\ll_n\delta^2.
\]

\section{Non-reduced fibers of a pure-dimensional variety}\label{sec:plucker}
In this section, we apply the argument of Theorem \ref{thm:main} to the restriction of a Cayley form to a line in the Grassmannian.

\subsection{Cayley forms}\label{subsec:chow-divisor}
We briefly recall the properties of Cayley forms which will be used below. For the construction, we refer the reader to \cite[\S 3.1]{Chen1}, \cite[\S 2]{Liu-reduced} and \cite[\S 3.1]{LiuConics2026}.

Let $K$ be a number field with ring of integers $\O_K$, and let $X$ be a closed subscheme of $\mathbb P^n_K$ of pure dimension $0\leqslant d<n$ and degree $\delta$. Put $E=H^0(\mathbb P^n_K,\O(1))$, with coordinate sections $e_0,\ldots,e_n$. The Grassmannian $\check G=\Gr(d+1,E^\vee)$ parametrizes quotients of $E^\vee$ of dimension $d+1$, or equivalently subspaces $U$ of $E$ of dimension $d+1$. We denote by $V(U)$ the common zero locus of its elements and by $p_{i_0,\ldots,i_d}$, $0\leqslant i_0<\cdots<i_d\leqslant n$, the Pl\"ucker coordinates of $U$.

Let $p$ and $q$ be the projections of the incidence variety of pairs $(x,U)$ with $x\in V(U)$ to $\mathbb P^n_K$ and $\check G$, respectively. The Chow divisor $q_*p^*[X]$ (cf. \cite[\S 1.4, \S 1.7]{Fulton}) parametrizes the linear spaces $V(U)$ meeting $X$. An equation $\psi_X$ of this divisor in Pl\"ucker coordinates is called the \textit{Cayley form} of $X$. It has degree $\delta$. Writing the fundamental cycle of $X$ as $[X]=\sum_j m_j[X_j]$, where $m_j$ is the length of the local ring of $X$ at the generic point of the irreducible component $X_j$, we have $\psi_X=\prod_j\psi_{X_j}^{m_j}$ up to a scalar in the homogeneous coordinate ring of $\check G$ \cite[Proposition 3.1]{LiuConics2026}.

We denote by $h(\psi_X)$ the height \eqref{eq:height} of the coefficients in the basis of standard monomials $p_{I_1}\cdots p_{I_\delta}$, where $I_1\leqslant\cdots\leqslant I_\delta$ in the componentwise order on increasing $(d+1)$-tuples. This basis is defined over $\mathbb Z$ and remains a basis over every field \cite[Theorem 4.3, Corollaries 4.6 and 4.7]{BrunsVetter}. We use the same basis to compute $m_\p(\psi_X)$, $\|\psi_X\|_{\infty,v}$ and $\|\psi_X\|_{1,v}$.

Let $\mathscr X$ be the Zariski closure of $X$ in $\mathbb P^n_{\O_K}$. Its affine coordinate rings inject into their localizations over $K$, so $\mathscr X$ is flat over $\O_K$ by Lemma \ref{lem:DVR-flat}. Every irreducible component of $\mathscr X$ dominates $\spec\O_K$. On each such component the fiber at $\p$ is locally defined by a uniformizer of $\O_{K,\p}$, so its components have codimension one by \cite[Theorem 10.1]{GTM150}. The dimension formula \cite[Propositions (5.6.4) and (5.6.5)]{EGAIV_2} then gives $\dim Y=d$ for every irreducible component $Y$ of $\mathscr X_\p$.

For $\p\in\spm\O_K$, choose a primitive representative of $\psi_X$ over $\O_{K,\p}$. Substituting the maximal minors of a matrix of indeterminates for the Pl\"ucker coordinates gives a primitive Chow form, since the standard monomials remain linearly independent over $\f_\p$. By \cite[\S 4.3.2 (i), (4.3.5)]{BGS94}, the Chow divisor specializes to that of $[\mathscr X_\p]$. The same linear independence shows that the reduction of our representative is a Cayley form of $[\mathscr X_\p]$, up to a scalar.

\subsection{Control of non-reduced fibers}\label{sec:height-comparison}
We equip $\O(1)$ with the Fubini--Study metrics induced by the standard Hermitian norms at the infinite places of $K$. We denote by $h_{\overline{\O(1)}}(X)$ the \textit{Arakelov height} of $X$ (cf. \cite[\S 4.3]{BGS94}), which is defined as 
\[
 h_{\overline{\O(1)}}(X)=\frac{1}{[K:\mathbb Q]}\,\adeg
 \left(\widehat c_1(\overline{\O(1)})^{d+1}\cdot[\mathscr X]\right).
\]

\begin{prop}[{\cite[Proposition 3.4]{LiuConics2026}}]\label{prop:cayley-height-comparison}
With the above notation, let $N(n,d)=\binom{n+1}{d+1}-1$ and $\mathcal H_n=\sum\limits_{i=1}^n\frac{1}{i}$. Then we have
\begin{equation}\label{eq:cayley-comparison}
 \begin{split}
 -\tfrac12\log\binom{N(n,d)+\delta}{\delta}-\tfrac{(d+1)\delta}{2}\mathcal H_n
 &\leqslant h(\psi_X)-h_{\overline{\O(1)}}(X)\\
 &\leqslant 4^{d+2}(d+1)^4n^2\log(2d+2)\,\delta .
 \end{split}
\end{equation}
\end{prop}

We now give an upper bound for the product of the norms of the maximal ideals in $\mathcal Q(\mathscr X)$ defined in \eqref{eq:bad-set}.
\begin{theo}\label{thm:plucker-bound}
Let $X$ be a nonempty reduced closed subscheme of $\mathbb P^n_K$ of pure dimension $0\leqslant d<n$ and degree $\delta$. Suppose that the closed fibers of its Zariski closure $\mathscr X$ in $\mathbb P^n_{\O_K}$ have no embedded associated points. For $\delta\geqslant2$, put
\begin{equation}\label{eq:plucker-constant}
 C_{\mathrm{Cay}}(n,d,\delta)
 =\log\bigl((2\delta-1)!\,\delta^\delta\bigr)+(2\delta-2)
     \left(\log\binom{N(n,d)+\delta}{\delta}+\delta\log\bigl(2(d+1)!\bigr)\right).
\end{equation}
Then $\mathcal Q(\mathscr X)$ is finite and
\begin{equation}\label{eq:plucker-bound}
 \frac{1}{[K:\mathbb Q]}\sum\limits_{\p\in\mathcal Q(\mathscr X)}\log N(\p)
 \leqslant(2\delta-2)h(\psi_X)+C_{\mathrm{Cay}}(n,d,\delta).
\end{equation}
For the Arakelov height of $X$, we have
\begin{equation}\label{eq:pure-arithmetic-intro}
 \begin{split}
 \frac{1}{[K:\mathbb Q]}\sum\limits_{\p\in\mathcal Q(\mathscr X)}\log N(\p)
 &\leqslant(2\delta-2)h_{\overline{\O(1)}}(X)+C_{\mathrm{Cay}}(n,d,\delta)\\
 &\quad +(2\delta-2)\,4^{d+2}(d+1)^4n^2\log(2d+2)\,\delta .
 \end{split}
\end{equation}
The hypothesis on the closed fibers holds if they are Cohen--Macaulay, and it always holds when $d=0$. If $\delta=1$, we have $\mathcal Q(\mathscr X)=\emptyset$.
\end{theo}

\begin{proof}
By \cite[Proposition (3.2.1)]{EGAIV_2}, a closed fiber without embedded associated points is reduced if and only if its local ring at the generic point of each irreducible component has length one. Thus $\p\in\mathcal Q(\mathscr X)$ if and only if some component of $[\mathscr X_\p]$ has multiplicity greater than one. By \S \ref{subsec:chow-divisor}, this cycle has degree $\delta$, which proves the assertion for $\delta=1$.

Suppose that $\delta\geqslant2$. Let $u_1,\ldots,u_d,a,b$ be linear forms in $T_0,\ldots,T_n$ whose coefficients are independent indeterminates. We write
\begin{equation}\label{eq:plucker-pencil}
 \psi_X\left(u_1\wedge\cdots\wedge u_d\wedge(Sa+Tb)\right)
 =\sum\limits_{i=0}^\delta c_iT^iS^{\delta-i}.
\end{equation}
Here $S,T$ are indeterminates and the $c_i$ are polynomials in the coefficients of $u_1,\ldots,u_d,a,b$. For $d=0$, the left-hand side is $\psi_X(Sa+Tb)$.

The general linear section of $X$ defined by $u_1,\ldots,u_d$ has length $\delta$ by the definition of the degree. To see that it is reduced, observe that the incidence scheme of points of $X$ and $d$ linear forms vanishing at them is a vector bundle over $X$, hence reduced. The section is its generic fiber over the space of $d$-tuples of linear forms and is reduced by localization. In characteristic zero the section therefore consists of $\delta$ distinct geometric points.

By the definition of the Chow divisor, \eqref{eq:plucker-pencil} vanishes at $[S:T]$ if and only if $Sa(P)+Tb(P)=0$ for one of these points $P$. For distinct points $P,P'$, the polynomial $a(P)b(P')-a(P')b(P)$ is nonzero, since linear forms separate the two points. Thus the binary form has $\delta$ distinct roots, and $\Delta_\delta(c_0,\ldots,c_\delta)\ne0$ by \eqref{eq:binary-product}.

For $\p\in\mathcal Q(\mathscr X)$, the reduction of a primitive representative of $\psi_X$ has a repeated factor in the Pl\"ucker coordinate ring by \S \ref{subsec:chow-divisor}. Its restriction to the line in \eqref{eq:plucker-pencil} is therefore zero or has a repeated factor. In either case the discriminant vanishes.

Let $c$ be a nonzero coefficient of $\Delta_\delta(c_0,\ldots,c_\delta)$ as a polynomial in the coefficients of the linear forms. By \eqref{eq:disc-scaling} and the same argument as in the proof of Proposition \ref{prop:coefficient-bound}, we have
\[
 v_\p(c)\geqslant(2\delta-2)m_\p(\psi_X),\quad \forall\;\p\in\spm\O_K,
\]
with strict inequality for every $\p\in\mathcal Q(\mathscr X)$.

For $v\in M_{K,\infty}$, each Pl\"ucker coordinate in \eqref{eq:plucker-pencil} has $\ell^1$-norm at most $2(d+1)!$ by expansion of the determinant along its last row. Then by \eqref{eq:norm-product}, we have
\[
 \max_{0\leqslant i\leqslant\delta}\|c_i\|_{1,v}
 \leqslant\bigl(2(d+1)!\bigr)^\delta\|\psi_X\|_{1,v}
 \leqslant\binom{N(n,d)+\delta}{\delta}\bigl(2(d+1)!\bigr)^\delta\|\psi_X\|_{\infty,v}.
\]
Hence we obtain \eqref{eq:plucker-bound} by \eqref{eq:norm-substitution}, \eqref{eq:disc-norm} and Lemma \ref{lem:arithmetic} applied to $\psi_X$ and $c$ with $r=2\delta-2$. Then \eqref{eq:pure-arithmetic-intro} follows from Proposition \ref{prop:cayley-height-comparison}.

Finally, a Cohen--Macaulay scheme has no embedded associated points by \cite[Proposition (5.7.5)]{EGAIV_2}, and every zero-dimensional fiber is Cohen--Macaulay.
\end{proof}

\begin{rema}
For fixed $n,d$, the additive term in \eqref{eq:pure-arithmetic-intro} is $O_{n,d}(\delta^2)$, since $\binom{N(n,d)+\delta}{\delta}\leqslant(\delta+1)^{N(n,d)}$ and $\log((2\delta-1)!\,\delta^\delta)=O(\delta\log\delta)$. If $d=n$, then $X=\mathbb P^n_K$ and $\mathcal Q(\mathscr X)=\emptyset$.
\end{rema}

\section{Optimality of the coefficient \texorpdfstring{$2\delta-2$}{2δ−2}}\label{sec:optimal}
In this section, we give examples over $\mathbb Q$ to show that the coefficient $2\delta-2$ in Theorem \ref{thm:main} and Theorem \ref{thm:plucker-bound} is optimal. We identify a rational prime $p$ with the maximal ideal $(p)$ of $\mathbb Z$ and write $\f_p=\mathbb Z/p\mathbb Z$.

\begin{theo}\label{thm:optimal}
Let $n\geqslant1$ and $\delta\geqslant2$ be integers. For every $\epsilon>0$, there exist integral hypersurfaces $X$ of degree $\delta$ in $\mathbb P^n_{\mathbb Q}$ of arbitrarily large height $h(X)$ such that
\begin{equation}\label{eq:optimal-hypersurface}
 0<\sum\limits_{p\in\mathcal Q(\mathscr X)}\log p-(2\delta-2)h(X)<\epsilon,
\end{equation}
where $\mathscr X$ is the Zariski closure of $X$ in $\mathbb P^n_{\mathbb Z}$ and $\mathcal Q(\mathscr X)$ is defined in \eqref{eq:bad-set}.
\end{theo}

\subsection{The case of hypersurfaces}
We consider hypersurfaces defined by binary forms with integer coefficients and squarefree discriminant. For such a hypersurface, the product of the primes of non-reduced reduction is the absolute value of the discriminant.

Let $\delta\geqslant2$ be an integer. For a binary form $f$ of degree $\delta$ with real coefficients, we write
\[
 f(T,S)=\sum\limits_{i=0}^\delta a_iT^iS^{\delta-i},\qquad
 \|f\|_\infty=\max\limits_{0\leqslant i\leqslant\delta}|a_i|,\qquad
 \Delta(f)=\Delta_\delta(a_0,\ldots,a_\delta),
\]
where $\Delta_\delta$ is defined in Lemma \ref{lem:universal-discriminant}. We identify $f$ with its coefficient vector $(a_0,\ldots,a_\delta)$.

\subsubsection{}\label{subsubsec:squarefree}
We first explain how to impose conditions on the real coefficients and on the reduction modulo $2$ in the density theorem of Bhargava, Shankar and Wang.

For a prime $p$, let $\rho_p$ be the proportion of vectors in $(\mathbb Z/p^2\mathbb Z)^{\delta+1}$ at which $\Delta_\delta$ is nonzero modulo $p^2$. An integer is called squarefree if it is nonzero and is not divisible by the square of any prime.

Let $H$ be a positive integer. We take all proportions below among the $(2H+1)^{\delta+1}$ integral vectors in $[-H,H]^{\delta+1}$. By \cite[Theorem 1, Proposition A.1]{BSW2025}, the proportion of forms with squarefree discriminant tends to $\prod\limits_p\rho_p>0$ as $H$ tends to infinity.

Let $B\subset(-1,1)^{\delta+1}$ be a product of nonempty open intervals, and let $g\in\f_2[T]$ be a monic separable polynomial of degree $\delta$. We claim that the proportion of forms $f$ with squarefree discriminant satisfying
\[
 f/H\in B,\qquad f(T,1)\equiv g(T)\pmod 2
\]
has a positive lower limit as $H$ tends to infinity.

Indeed, fix an integer $M\geqslant2$. By the Chinese remainder theorem, the proportion of forms such that $p^2\nmid\Delta(f)$ for all $p\leqslant M$ tends to $\prod\limits_{p\leqslant M}\rho_p$. If we impose the above two conditions in addition, the proportion tends to
\begin{equation}\label{eq:finite-proportion}
 \frac{\operatorname{vol}(B)}{2^{\delta+1}}\cdot
 \frac{1}{2^{\delta+1}}\prod\limits_{2<p\leqslant M}\rho_p,
\end{equation}
where $\operatorname{vol}(B)$ is the product of the lengths of the intervals defining $B$.

To see this, put $q=\prod\limits_{p\leqslant M}p^2$. If the interval for $a_i/H$ has length $l$, then each residue class modulo $q$ gives $Hl/q+O(1)$ choices for $a_i$. This gives the first factor in \eqref{eq:finite-proportion}.

The factor $1/2^{\delta+1}$ comes from fixing the parity of each coefficient. Since $g$ is monic and separable of degree $\delta$, $\Delta(f)$ is odd by \eqref{eq:binary-product}. Hence the product in \eqref{eq:finite-proportion} runs only over the odd primes.

In the whole box $[-H,H]^{\delta+1}$, the proportion of forms for which $p^2\nmid\Delta(f)$ for all $p\leqslant M$ but $\Delta(f)$ is not squarefree tends to
\[
 \prod\limits_{p\leqslant M}\rho_p-\prod\limits_p\rho_p.
\]
As $M$ tends to infinity, this difference tends to zero, whereas \eqref{eq:finite-proportion} tends to a positive number.

We fix $M$ such that the difference is less than half of \eqref{eq:finite-proportion}. The exceptional forms with the two additional conditions are among those counted in the whole box. The required lower limit is therefore at least half of \eqref{eq:finite-proportion}.

\subsubsection{}
We now choose $B$ to control the absolute value of the discriminant and $g$ to ensure the irreducibility of $f$.

\begin{lemm}\label{lem:binary-choice}
For every $\epsilon>0$, there exist binary forms $f\in\mathbb Z[T,S]$ of degree $\delta$ with arbitrarily large $\|f\|_\infty$ such that $f$ is irreducible over $\mathbb Q$, $\Delta(f)$ is squarefree and
\begin{equation}\label{eq:binary-choice}
 1<\frac{|\Delta(f)|}{\|f\|_\infty^{2\delta-2}}<e^\epsilon.
\end{equation}
\end{lemm}
\begin{proof}
For $0<t<1$, the roots of $T^\delta-t$ all have absolute value $t^{1/\delta}$. By \eqref{eq:res-disc} and \eqref{eq:resultant-roots}, we have
\[
 |\Delta(T^\delta-tS^\delta)|=\left(\delta t^{(\delta-1)/\delta}\right)^\delta=\delta^\delta t^{\delta-1}.
\]
Since $\|T^\delta-tS^\delta\|_\infty=1$ and $\delta^\delta t^{\delta-1}$ increases from $0$ to $\delta^\delta$, we can choose $t$ such that \eqref{eq:binary-choice} holds.

The quotient in \eqref{eq:binary-choice} is continuous away from the origin and is invariant under multiplication of $f$ by a nonzero scalar. We may therefore take for $B$ an open box in $(-1,1)^{\delta+1}$ containing the coefficient vector of $(T^\delta-tS^\delta)/2$ on which \eqref{eq:binary-choice} holds.

We take for $g$ a monic irreducible polynomial of degree $\delta$ over $\f_2$. Indeed, in the field with $2^\delta$ elements, every element of degree $i$ over $\f_2$ satisfies $x^{2^i}=x$. Since $\sum\limits_{i=1}^{\delta-1}2^i<2^\delta$, some element has degree $\delta$, and we may take its minimal polynomial for $g$.

As $g$ is separable, \S \ref{subsubsec:squarefree} gives infinitely many integral forms with squarefree discriminant satisfying both conditions. By homogeneity, $f/H\in B$ gives \eqref{eq:binary-choice}.

The congruence modulo $2$ implies that $a_\delta$ is odd. Hence $f(T,1)$ is irreducible over $\mathbb Q$ by Gauss's lemma, and so is $f$ since $S$ does not divide it. The norms $\|f\|_\infty$ are unbounded, as each bounded box contains only finitely many integral vectors.
\end{proof}

\subsubsection{}
We now determine the primes of non-reduced reduction for the hypersurfaces obtained from these forms.

\begin{proof}[Proof of Theorem \ref{thm:optimal}]
Let $f$ be a binary form given by Lemma \ref{lem:binary-choice}, and let $X\subset\mathbb P^n_{\mathbb Q}$ be defined by $f(T_0,T_1)=0$. An irreducible polynomial over a field remains prime after adjoining indeterminates, since the quotient is a polynomial ring over a domain. Hence $X$ is integral.

If a prime $p$ divided all the coefficients of $f$, then $p^{2\delta-2}$ would divide $\Delta(f)$ by \eqref{eq:disc-scaling}, contrary to the squarefreeness of $\Delta(f)$. Thus $f$ is primitive. By Lemma \ref{lem:closure} and \eqref{eq:height}, the same equation defines $\mathscr X$ over $\mathbb Z$ and $h(X)=\log\|f\|_\infty$.

For every prime $p$, the reduction of $f$ modulo $p$ is a nonzero binary form of degree $\delta$. By \eqref{eq:binary-product}, it has a repeated linear factor over an algebraic closure of $\f_p$ if and only if $p\mid\Delta(f)$. Since $\f_p$ is perfect, this is equivalent to having a repeated irreducible factor over $\f_p$.

Adjoining the other variables preserves this criterion. By Lemma \ref{lem:reduced} and the squarefreeness of $\Delta(f)$, we obtain
\[
 \sum\limits_{p\in\mathcal Q(\mathscr X)}\log p
 =\sum\limits_{p\mid\Delta(f)}\log p=\log|\Delta(f)|.
\]
Taking logarithms in \eqref{eq:binary-choice} gives \eqref{eq:optimal-hypersurface}. Since $h(X)$ can be arbitrarily large, the coefficient $2\delta-2$ in Theorem \ref{thm:main} cannot be decreased.
\end{proof}

\subsection{Optimality in higher dimension}
We embed the hypersurfaces constructed above in a coordinate linear subspace and compute their Cayley forms.

\begin{coro}\label{cor:plucker-sharp}
Let $0\leqslant d<n$ and $\delta\geqslant2$ be integers. The coefficient $2\delta-2$ in \eqref{eq:plucker-bound} and \eqref{eq:pure-arithmetic-intro} is optimal even for integral subvarieties of $\mathbb P^n_{\mathbb Q}$ of dimension $d$ and degree $\delta$ whose schematic closures in $\mathbb P^n_{\mathbb Z}$ have Cohen--Macaulay closed fibers.
\end{coro}
\begin{proof}
Let $X$ be the hypersurface constructed in the proof of Theorem \ref{thm:optimal} in $\mathbb P^{d+1}_{\mathbb Q}$, with equation $f(T_0,T_1)=0$. We embed $\mathbb P^{d+1}_{\mathbb Q}$ in $\mathbb P^n_{\mathbb Q}$ by the first $d+2$ coordinates.

This embedding is defined over $\mathbb Z$, so it preserves the closed fibers of $\mathscr X$ up to isomorphism. Each is a hypersurface in $\mathbb P^{d+1}_{\f_p}$ and hence is Cohen--Macaulay.

We use the notation of \S \ref{subsec:chow-divisor}. For $i=0,1$, let $I_i$ be the increasing tuple obtained by deleting $i$ from $(0,\ldots,d+1)$ and $p_{I_i}$ the corresponding Pl\"ucker coordinate on $\check G$.

Over $\overline{\mathbb Q}$, each linear factor $uT_0+vT_1$ of $f$ defines a $d$-plane in the coordinate subspace. This plane meets $V(U)$ for $U\in\check G$ if and only if
\[
 u p_{I_0}-v p_{I_1}=0.
\]
Indeed, the left-hand side is, up to sign, the determinant obtained by appending the row $(u,v,0,\ldots,0)$ to the first $d+2$ columns of a matrix whose rows form a basis of $U$. This linear form is therefore a Cayley form of the $d$-plane.

Taking the product over the $\delta$ distinct linear factors of $f$, we may choose
\[
 \psi_X=f(p_{I_0},-p_{I_1}).
\]

Since $I_1\leqslant I_0$ in the componentwise order, all the monomials in this expression are distinct standard monomials. Thus $h(\psi_X)=\log\|f\|_\infty$, and \eqref{eq:optimal-hypersurface} holds with $h(\psi_X)$ in place of $h(X)$.

For fixed $n,d,\delta$, the difference $h(\psi_X)-h_{\overline{\O(1)}}(X)$ is bounded by Proposition \ref{prop:cayley-height-comparison}. Taking $\epsilon=1$ and letting $\|f\|_\infty$ tend to infinity, we see that the quotient of $\sum\limits_{p\in\mathcal Q(\mathscr X)}\log p$ by either height tends to $2\delta-2$. This proves the assertion.
\end{proof}

\section*{Declaration}
\subsection*{Conflict of interest statement}
The author declares that there is no potential conflict of interest.
\subsection*{Ethical statement}
The author guarantees that the manuscript has neither been published elsewhere nor submitted for publication in another journal, and will not be submitted to other journals while being reviewed. 

The author takes responsibility for the manuscript and certifies that its main results are original and that all necessary sources are cited. 

The author will inform the editors immediately if any error is found in the manuscript after submission.

Part of the work is accomplished with the help of ChatGPT 6.2.
\subsection*{The data availability statement}
The proofs and examples in this article do not rely on any dataset. 
\backmatter

\bibliography{liu}
\bibliographystyle{smfplain}

\end{document}